\documentclass[a4paper,11pt]{article}
\usepackage{amssymb,amsmath,amsthm,amsfonts}
\usepackage{bookmark}
\usepackage{graphicx}
\usepackage{authblk}
\usepackage{indentfirst}
\usepackage{url}
\usepackage{fancyhdr}
\usepackage[numbers]{natbib}
\usepackage{mathtools}
\usepackage[english]{babel}
\usepackage{caption}
\usepackage{hyperref}
\usepackage{booktabs,enumitem,xcolor}
\usepackage{tikz}
\usetikzlibrary{arrows.meta, positioning}

\definecolor{utInk}{HTML}{17354C}
\definecolor{utBlue}{HTML}{C00087}
\definecolor{utAccent}{HTML}{A34316}
\definecolor{utInternal}{HTML}{1659D4}
\tikzset{
  ut diagram/.style={x=1pt,y=1pt,line cap=round,line join=round,
    draw=utInk,line width=1.12pt,every node/.style={font=\normalsize,text=black,inner sep=1.5pt}},
  ut over/.style={preaction={draw=white,line width=4.6pt,line cap=butt}},
  ut flow/.style={-{Stealth[length=4.6pt,width=4.2pt]},line width=1pt},
  ut guide/.style={line width=.55pt,draw=black!70}
}

\newtheorem{theorem}{Theorem}[section]
\newtheorem{corollary}[theorem]{Corollary}

\newtheorem{lemma}[theorem]{Lemma}

\theoremstyle{definition}

\newcommand{\Q}{\mathbb Q}
\newcommand{\Z}{\mathbb Z}
\newcommand{\Om}{\Omega}

\newcommand{\Hil}{\operatorname{Hilb}}

\newcommand{\Lie}{\mathbb L}
\newcommand{\coker}{\operatorname{coker}}

\newcommand{\R}{\mathbb R}
\newcommand{\C}{\mathbb C}
\newcommand{\B}{\mathcal B}
\newcommand{\A}{\mathcal A}
\newcommand{\E}{\mathcal E}
\newcommand{\NN}{\mathbb Z_{\ge0}}
\newcommand{\sg}{\mathcal S}

\bookmarksetup{depth=2}
\title{Realizing algebraic numbers as radii of convergence of Poincaré series of loop spaces}
\hypersetup{pdftitle={Realizing algebraic numbers as radii of convergence of Poincaré series of loop spaces},
  pdfauthor={Jian Liu, Xiugui Liu and Kefeng Liu}}

\author[1]{Jian Liu}
\author[1]{Kefeng Liu}%
\author[2]{Xiugui Liu}
\affil[1]{Mathematical Science Research Center, Chongqing University of Technology, Chongqing 400054, China}
\affil[2]{School of Mathematical Sciences, Nankai University, Tianjin 300071, China}

\makeatletter
    \renewcommand*{\@fnsymbol}[1]{\ensuremath{\ifcase#1\or \dagger\or *\or *\or
   \mathsection\or \else\@ctrerr\fi}}
\makeatother
\date{}

\begin{document}
\maketitle

\paragraph{Abstract}
Let $P_Z(z)$ denote the Poincar\'e series of $H_*(\Omega Z;\Q)$ for a finite simply connected CW complex $Z$. We prove that every real algebraic number $r\in(0,1)$ occurs as the radius of convergence of such a series of degree at most two over $\Q(z)$. Moreover, $Z$ can be constructed using sums of Whitehead products as attaching maps, and $r$ can be chosen to be a simple pole of $P_Z$. A rational realization exists if and only if some positive integer power of $1/r$ is a Perron number. We give explicit realizations of the two roots of $9z^2-9z+1$ attaining the minimum possible degrees.

\paragraph{Keywords}
{\small Rational homotopy theory, based loop space, Poincar\'e series, Whitehead product, algebraic generating function, Perron number.\par}


\tableofcontents

\section{Introduction}\label{sec:intro}
Let $Z$ be a finite simply connected CW complex. Denote by $P_Z(z)$ the Poincar\'e series of $H_*(\Omega Z;\Q)$ and by $\rho_Z$ its radius of convergence. Thus
\[
 P_Z(z)=\sum_{j\ge0}\dim_{\Q}H_j(\Om Z;\Q)\,z^j,\qquad
 \rho_Z^{-1}=\limsup_{j\to\infty}\bigl(\dim_{\Q}H_j(\Om Z;\Q)\bigr)^{1/j}.
\]
Liu, Xie and Liu \cite{LXL} gave two families of algebraic numbers which occur as $\rho_Z$. F\'elix, Halperin and Thomas \cite[Problem~17, p.~520]{FHT1} asked for an explicit number in $(0,1)$ which does not occur as $\rho_Z$. In \cite{LLL}, the authors answered this question by constructing computable Liouville numbers.

\subsection{Main results}

\begin{theorem}\label{main}
For every real algebraic number $0<r<1$, there is a finite simply connected CW complex $Z$ with
\[
 \rho_Z=r,\qquad [\Q(z,P_Z):\Q(z)]\le2.
\]
We may take $Z$ to be the cofiber of a map between finite wedges of simply connected spheres given by sums of Whitehead products. The series $P_Z$ can be chosen to have a simple pole at $r$.
\end{theorem}

In particular, any number answering Problem~17 is transcendental. To determine when degree one suffices, recall that a Perron number is a real algebraic integer greater than one whose other conjugates have strictly smaller modulus. We call a positive real number weak Perron if some positive integer power of it is a Perron number.

\begin{theorem}\label{rational}
For $0<r<1$, the following conditions are equivalent.
\begin{enumerate}[label=(\roman*),font=\upshape,leftmargin=2.2em,itemsep=0pt]
\item\label{cond:rational-series} There is a finite simply connected CW complex $Z$ with $\rho_Z=r$ and $P_Z\in\Q(z)$.
\item\label{cond:conjugates} The number $1/r$ is an algebraic integer and $|\alpha|\ge r$ for every conjugate $\alpha$ of $r$.
\item\label{cond:weak-perron} The number $1/r$ is weak Perron.
\end{enumerate}
Under these conditions we may take $r$ to be a simple pole of the rational series $P_Z$.
\end{theorem}

The two roots of $9z^2-9z+1$ illustrate the distinction between the two degrees. The smaller root admits a rational realization, whereas the larger root requires degree two. Explicit complexes are given in Section~\ref{sec:certificate}.

\subsection{Outline of the proof}
Let $X$ be a finite wedge of simply connected spheres. We adjoin spheres to $X\times X$ and attach cells by Whitehead products of the old and new sphere classes. The coefficients of these products give a map $\phi$ of free modules over $H_*(\Om(X\times X);\Q)$. For a shift $a$, a class of degree $j$ in the cokernel contributes in degree $a+j$, while a class of degree $j$ in the kernel contributes in degree $a+j+1$. Lemma~\ref{model} reduces the calculation of $\rho_Z$ to the equality \eqref{target} at $r$.

For the columns in \eqref{cols}, words in the second factor record walks on $\Z$. Write $x,y$ for the series of positive and negative steps. The series of walks from $0$ to $k$ is
\[
 G_k=\frac{1}{\Delta}\left(\frac{2x}{1+\Delta}\right)^k,\qquad
 \Delta=\sqrt{1-4xy},\quad \Delta(0)=1 .
\]
In Lemma~\ref{branch} we choose the step series so that $\Delta(r)\in\Q(r)$ is positive and its image under $r\mapsto\alpha$ is negative at every other positive conjugate $\alpha<1$. For $0<\alpha<r$ this image differs from the positive value $\Delta(\alpha)$ of the power series. One walk gives a term in $G_k$ and two walks give a term in $G_k^2$. For every positive conjugate $\alpha\ne r$ in $(0,1)$, the images of these two terms under $r\mapsto\alpha$ therefore have opposite signs.

By shifting the two presentations, we separate the conjugates of $r$ in the open unit disk. A congruence in $\Z[r]$ and Lemma~\ref{round} then give integral multiplicities in \eqref{target}. The rational case uses only Lemmas~\ref{model} and~\ref{round} of the construction.

Section~\ref{sec:top} develops the Whitehead product construction and derives the generating functions for walks on $\Z$.
In Section~\ref{sec:realization}, we prove Theorem~\ref{main}.
Section~\ref{sec:rational} proves Theorem~\ref{rational} and gives explicit realizations of the two roots of $9z^2-9z+1$.

\section{Whitehead products and walks on the integers}\label{sec:top}

Let $X=\bigvee_i S^{d_i+1}$, where $i$ ranges over a finite alphabet and $d_i\ge1$. We give the letter $i$ weight $d_i$ and a word the sum of the weights of its letters. Write $\Hil$ for the Hilbert series of a graded rational vector space and set
\[
 T=\sum_i z^{d_i},\quad H=(1-T)^{-1},\quad
 \B=\Q\langle X_i\rangle\otimes\Q\langle Y_i\rangle,\quad R=\Hil(\B)=H^2 .
\]
Here $X_i,Y_i$ are the loop generators of degree $d_i$ in the two factors of $\Om(X\times X)$. All tensor products are graded and taken over $\Q$. Put $\NN=\{0,1,\ldots\}$.

\subsection{The loop space series of a cofiber}
For a degree-zero map $\phi\colon\B\otimes F\to\B\otimes E$ of free left $\B$-modules, write
\[
 M=\Hil(\coker\phi),\qquad K=\Hil(\ker\phi),\qquad
 V=(M+zK)/R .
\]
We take $E,F$ to be finite-dimensional graded rational vector spaces with fixed homogeneous bases. Give $E$ auxiliary degree zero and $F$ positive degrees. We require each column of $\phi$ to be an integral linear combination of $X_i v$ and $Y_i v$ for basis vectors $v$ of $E$.

\begin{lemma}\label{model}
Given a finite list of such maps, a positive integer shift $a$ for each map and $P\in z\NN[z]$, there is a finite simply connected CW complex $Z$ obtained by attaching cells to a wedge of spheres along sums of Whitehead products, with
\begin{equation}\label{series}
 P_Z=\frac{R}{1-RP-\sum z^a(M+zK)} .
\end{equation}
If $T(r)<1$ and
\begin{equation}\label{target}
 (1-T(r))^2=P(r)+\sum r^a V(r),
\end{equation}
then $\rho_Z=r$ and $r$ is a simple pole of $P_Z$.
\end{lemma}
\begin{proof}
For each map, wedge one $(a+1)$-sphere onto $X\times X$ for each basis vector of $E$. A basis vector of $F$ of degree $m$ gives an $(a+m+2)$-cell. In its column replace $X_i v$ and $Y_i v$ by the Whitehead products of the corresponding sphere inclusions, with signs chosen according to the bracket convention. The resulting sum gives the attaching map. A zero column gives a trivial attachment. Wedge on $[z^j]P$ further $(j+1)$-spheres for each $j$. The product cells of $X\times X$ attach by the mixed Whitehead products, so all attaching maps take values in the initial wedge.

In the free Lie model of $X\times X$ \cite{Quillen,FHT1}, the mixed cells give generators $W_{ij}$ of degree $d_i+d_j+1$. Sending $W_{ij}$ to zero gives a projection onto $\mathfrak g=\Lie(X_i)\oplus\Lie(Y_i)$ with zero differential. On enveloping algebras the target is $U\mathfrak g=\B$ and the source is
\[
 \Q\langle X_i,Y_j,W_{ij}\rangle,\qquad
 \partial X_i=\partial Y_j=0,\qquad
 \partial W_{ij}=X_iY_j-(-1)^{d_i d_j}Y_jX_i .
\]
Expand each $W_{ij}$ to $X_iY_j$ and filter by the number of pairs of positions with an $X$ to the left of a $Y$ in the expanded word. The two terms of $\partial W_{ij}$ preserve this number and lower it by one, respectively. Thus $\partial_0 W_{ij}=X_iY_j$ in the associated graded.

The adjacent $XY$ pairs of a fixed expanded word are disjoint. Replacing any subset of them by the corresponding $W_{ij}$ gives all words with this expansion. Their span is the tensor product, in word order, of the two-term complexes $\Q W_{ij}\to\Q X_iY_j$ at the pairs and the one-dimensional factors at the unpaired letters. Hence only the words with no adjacent $XY$ contribute to homology. These are the $Y$-words followed by $X$-words. They are cycles in the original complex and project to a basis of $\B$. The filtration is finite in each degree, so the projection is a quasi-isomorphism. The natural Poincar\'e--Birkhoff--Witt decomposition gives the same assertion for the Lie algebras.

Adjoin the remaining generators one at a time, starting with the new sphere classes. Filter by the number of occurrences of the last generator. Its differential lies in the preceding model, so the associated graded adjoins a free cycle. The free product normal form on enveloping algebras, the K\"unneth formula and PBW show that this preserves quasi-isomorphisms. Again the filtration is finite in each degree.

Let $D$ be the span of the new sphere and attaching generators. As graded Lie algebras we have
\[
 \mathfrak g * \Lie(D)\ \cong\ \mathfrak g\ltimes\Lie(\B\otimes D).
\]
The action of $\mathfrak g$ on $\B\otimes D$ is left multiplication on $\B$, extended by derivations. The inverse sends $b\otimes u$ to the iterated adjoint action of $b$ on $u$. Both composites fix the generators. For an attaching generator $w$ corresponding to a basis vector $f$ of $F$, we obtain
\[
 \partial(b\otimes w)=(-1)^{|b|}b\phi(f).
\]
The sign change on the source preserves ranks. The degree of $w$ is $a+|f|+1$, so the summand of $\B\otimes D$ corresponding to $\phi$ has homology series $z^a(M+zK)$. The free spheres give $RP$. By PBW, multiplication identifies the enveloping complex with the tensor algebra on $\B\otimes D$ tensored with $\B$, in that order. Taking homology by tensor length gives \eqref{series}.

Write $\Phi(z)=RP+\sum z^a(M+zK)$. Since $T(r)<1$, the series of the source and target modules converge on a disk of radius greater than $r$. They bound $K$ and $M$ coefficientwise. By \eqref{target}, $\Phi(r)=1$. Since $\Phi(0)=0$ and the coefficients are nonnegative, we have $|\Phi(z)|\le \Phi(|z|)<1$ for $|z|<r$ and $\Phi'(r)>0$. Since $R(r)>0$, the first positive pole is simple and occurs at $r$.
\end{proof}

For example, take one generator and the columns $X_i$ for $i$ in a subset $I$ of the alphabet. The last $X$-letter distinguishes the images of the basis words, so $K=0$ and $V=1-\sum_{i\in I}z^{d_i}$. For two letters of weight $\ell$, put $b=2z^\ell$. Taking $[z^j]Q$ copies with shift $j$ gives the term $(1-b(r))Q(r)$ in \eqref{target} for any $Q\in z\NN[z]$.

\subsection{Walks of prescribed displacement}\label{sec:walk}
Fix a basis vector $u$ of $E$ and a letter $S$ with weight monomial $s=z^{d_S}$. Let $d=\dim E$ and choose integral matrices $A_i$ on $E$ with $A_S=0$. Take the columns
\begin{equation}\label{cols}
 X_i v-Y_i A_i v\quad(i\text{ any letter},\ v\text{ any basis vector}),
 \qquad Y_S u .
\end{equation}
Write $U$ for the series of words $i_1\cdots i_j$ with $A_{i_j}\cdots A_{i_1}u\ne0$, including the empty word. Then
\begin{align}
 M&=H(d-sU),& K&=M-R(d-dT-s),\label{MK}\\
 V&=d(1-T)+zs-(1+z)(1-T)sU .\label{V}
\end{align}
To see this, omit $Y_Su$ and reduce the rightmost $X$ first. The quotient has basis the $Y$-words times basis vectors of $E$. Indeed, on this space $Y_i$ acts by left multiplication and $X_i$ acts by
\[
 w\otimes v\longmapsto (-1)^{d_i |w|} wY_i\otimes A_i v .
\]
These actions commute up to the graded sign and give an inverse to the map sending a $Y$-word times a vector to its class. Restoring $Y_Su$ removes at most one line for each word. For the last occurrence of $S$ in $wS i_1\cdots i_j$, this subspace is spanned by $A_{i_j}\cdots A_{i_1}u$. Earlier occurrences contribute zero since $A_S=0$. Summing over the prefix $w$ gives $HsU$ for the image of the last column in the quotient. Rank-nullity gives \eqref{MK}, and substituting in $(M+zK)/R$ gives \eqref{V}.

In addition to $S$, take a separator $J$, a terminal letter $F_0$ and two neutral letters of weight $\ell$. Write $c,t$ for the weight monomials of $J,F_0$ and $b=2z^\ell$. Partition the step letters into four sets with weight polynomials $P_+,P_-,Q_+,Q_-\in z\NN[z]$. A step of sign $\pm$ consists of a single letter from $Q_\pm$ or a possibly empty string of neutral letters followed by a letter from $P_\pm$. Thus the two step series are
\[
 x=Q_++P_+/(1-b),\qquad y=Q_-+P_-/(1-b).
\]

\begin{lemma}\label{walk}
For $p\in\{1,2\}$ and $k\ge1$, there are matrices in \eqref{cols} for which, writing $L=(1-x-y)^{-1}$, we have
\begin{align}
 \Delta&=\sqrt{1-4xy},\quad \Delta(0)=1,\qquad
 G_k=\frac1{\Delta}\left(\frac{2x}{1+\Delta}\right)^k,\label{G}\\
 U&=\frac{1}{1-b}\sum_{j=1}^{p} c^{j-1}L^j
       +c^{p-1}t(L^p-G_k^p).\label{suffix}
\end{align}
For $p=1,2$ the dimensions of $E$ are $5,12$, respectively. Omitting the neutral letters gives $b=0$ and dimensions $3,7$.
\end{lemma}
\begin{proof}
The series for a walk of displacement zero is $\sum_{n\ge0}\binom{2n}{n}(xy)^n=1/\Delta$. Let $C$ count walks from $0$ to their first visit to $1$. After an initial negative step, split the walk at its first return to $0$. Thus $C=x+yC^2$ and the solution with zero constant term is $C=2x/(1+\Delta)$. Splitting at the first visits to $1,\ldots,k$ leaves a walk of displacement zero. Hence $G_k=C^k/\Delta$ counts walks of displacement $k$.

For $1\le j\le p$ take two copies of the block $(a,e_1,\ldots,e_{j-1},v)$, one active and one waiting. Start with $u=(1,0)$ in the first active block. A neutral letter sends either copy identically to the waiting block. A letter from $P_\pm$ acts on either copy, and one from $Q_\pm$ acts only on the active copy. In each case the image is in the active block with $v$ replaced by $v\pm a$.

For $j<p$, the separator sends the active block to the next active block by
\[
 (a,e_1,\ldots,e_{j-1},v)\longmapsto(a,e_1,\ldots,e_{j-1},v-ka,0).
\]
On the last active block $F_0$ has image $(e_1,\ldots,e_{p-1},v-ka)$ in a terminal block of dimension $p$. All remaining transitions are zero, including the action of $S$ and the action of every letter on the terminal block. Shared letters act on each copy according to its $p$ and $k$. When $b=0$ we omit the waiting blocks.

A word ending in stage $j$ consists uniquely of $j$ walks, $j-1$ separators and a possibly empty final string of neutral letters. The first coordinate of its image is one. These words give $c^{j-1}L^j/(1-b)$. The terminal vector vanishes precisely when every walk has displacement $k$. Subtracting these words from the words ending in $F_0$ gives $c^{p-1}t(L^p-G_k^p)$, proving \eqref{suffix}.
\end{proof}

Set $s=c=t=z^\ell$. Denote by $V_0$ the expression obtained from \eqref{V} by omitting the term in $G_k^p$ from \eqref{suffix}. Substitution gives
\begin{equation}\label{split}
 V=V_0+(1+z)(1-T)z^{(p+1)\ell}G_k^p .
\end{equation}
For fixed $p$, the function $V_0$ is rational and independent of $k$.

\section{Realization of algebraic radii}\label{sec:realization}

Fix a real algebraic number $0<r<1$ with primitive irreducible polynomial $f\in\Z[z]$. Put
\[
 \A=\Z[r],\qquad \sg=\{\alpha\in\C:f(\alpha)=0,\ |\alpha|<1\},\qquad
 s_0=|\sg|,\qquad M_*=\max_{\alpha\in\sg}|\alpha|.
\]
For $w\in\Q(r)$, write $w_\alpha$ for its image under $r\mapsto\alpha$. We use the real vector space
\[
 \E=\{(w_\alpha)_{\alpha\in\sg}: w_{\bar\alpha}=\overline{w_\alpha}\}.
\]
Our aim is to choose the walks so that
\[
(1-T(r))^2-\sum r^aV(r)=P(r)+(1-2r^\ell)Q(r)
\]
for some $P,Q\in z\NN[z]$. The two terms on the right are realized by free spheres and the two-column maps of Section~\ref{sec:top}, respectively.

\subsection{Interpolation at the conjugates of \texorpdfstring{$r$}{r}}\label{sec:approx}
Evaluation on $\sg$ identifies the real polynomials of degree $<s_0$ with $\E$. For every $h\ge0$, the image of $r^h\A$ is dense in $\E$. Indeed, given $(w_\alpha)\in\E$ and $j\ge h$, interpolate $w_\alpha/\alpha^j$, round the coefficients to integers and multiply the resulting polynomial by $z^j$. The error at each $\alpha$ is at most $s_0 M_*^j/2$.

For $\ell\ge1$ put $b(z)=2z^\ell$ and set
\[
 m_0=\max(\ell,s_0),\qquad U_*(z)=\sum_{i=0}^{m_0-1}z^i,\qquad
 K_*=1+\left\lceil\|f\|_1/2\right\rceil,
\]
where $\|f\|_1$ is the sum of the absolute values of the coefficients of $f$.

\begin{lemma}\label{round}
Let $h\ge1$, $\gamma>4K_*+2$ and $w\in r^h\A$. Suppose that the real polynomial of degree $<s_0$ interpolating
\[
 \left(\alpha^{-h} w_\alpha-\gamma U_*(\alpha)\right)_{\alpha\in\sg}
\]
has all coefficients of absolute value $<\gamma/2$. Then we have
\begin{equation}\label{coding}
 w=P(r)+(1-b(r))Q(r),\qquad P,Q\in z^h\NN[z].
\end{equation}
\end{lemma}
\begin{proof}
Choose $A\in\Z[z]$ with $A(r)=w/r^h$. Adding the interpolating polynomial to $\gamma U_*$ gives a polynomial $A_0$ agreeing with $A$ on $\sg$. Its coefficients in degrees $0,\ldots,m_0-1$ exceed $\gamma/2$.

Put $f_s=\prod_{\alpha\in\sg}(z-\alpha)$. If $f$ has $e>0$ roots outside $\sg$, let $D_j$ be the real polynomial of degree $<e$ with
\[
 D_j(\beta)=\frac{A(\beta)-A_0(\beta)}
                   {f_s(\beta)\,\beta^{m_0+je}}
\]
at each of these roots $\beta$. Since $|\beta|\ge1$, the coefficients of $D_j$ are bounded independently of $j\ge0$. For $N\ge1$ set
\[
 A_1=A_0+f_s\,\frac1N\sum_{j=0}^{N-1}z^{m_0+je}D_j .
\]
Then $A_1$ agrees with $A$ at every root of $f$. The supports of $z^{m_0+je}D_j$ are disjoint. Hence the coefficients of $A_1-A_0$ are $O(1/N)$, including the case where some $|\beta|=1$. Choose $N$ so that their absolute values are at most one. If $e=0$, put $A_1=A_0$.

Write $A_1-A=fD$ over $\R[z]$ and round the coefficients of $D$ to the nearest integers to obtain $\widehat D$. Then $I=A+f\widehat D$ satisfies $I(r)=A(r)$ and differs from $A_1$ coefficientwise by at most $\|f\|_1/2$. Its first $\ell$ coefficients are at least $K_*$ and the remaining ones are at least $-K_*$. Take $n\ge\max(\deg I,\ell)$ and set
\[
 Q_0=K_*\sum_{i=0}^n z^i,\qquad P_0=I-(1-2z^\ell)Q_0 .
\]
In degrees below $\ell$ we subtract $K_*$ from the coefficients of $I$, in degrees $\ell$ through $n$ we add $K_*$, and in higher degrees we add nonnegative coefficients. Thus $P=z^hP_0$ and $Q=z^hQ_0$ give \eqref{coding}.
\end{proof}

The strict inequalities in Lemma~\ref{round} hold in a neighborhood of the tuple $(\gamma\alpha^h U_*(\alpha))_{\alpha\in\sg}$. We use \eqref{coding} both to fill the remaining term of \eqref{target} and to choose the steps of a walk. Indeed, applied to $w=(1-b(r))x$, it gives $x=Q(r)+P(r)/(1-b(r))$. For positive $\alpha\in\sg$ with $b(\alpha)<1$, the letters used for these steps have total weight $P(\alpha)+Q(\alpha)\le x_\alpha$.

\subsection{The step series and the square root}\label{sec:branches}
We use the same step letters for $p=1,2$ and all $k$. Give the two neutral letters and $S,J,F_0$ weight $\ell\ge2$ with $5M_*^\ell<1/4$. Choose $\gamma>4K_*+2$ so large that
\[
 F(z)=\frac{\gamma U_*(z)}{1-2z^\ell}
 \quad\hbox{satisfies}\quad |F(\alpha)|>4\quad(\alpha\in\sg).
\]
This is possible since $U_*$ has no zeros in the open unit disk. Write $\tau_\alpha=|\alpha|F'(|\alpha|)/F(|\alpha|)$. In the following lemma $x,y$ denote the values of the step series at $r$.

\begin{lemma}\label{branch}
For all sufficiently large $n$, there are step series as in Section~\ref{sec:walk} with $x,y\in r^n\A$ and elements $D,Y\in1+r^{2n}\A$ such that
\begin{equation}\label{choice}
 y=r^n Y,\qquad r^n x=D-YD^2,\qquad
 \delta=1-2YD,\qquad
 \delta^2=1-4xy,\qquad \frac{2x}{1+\delta}=\frac{D}{r^n}.
\end{equation}
We have $\delta_r>0$ and $|D_\beta|<1$ for every $\beta\in\sg$. For $\alpha\in\sg\setminus\{r\}$ we have $|D_\alpha|>|\alpha|^n$ and, for every positive $\beta\in\sg$ distinct from $\alpha$,
\begin{equation}\label{dom}
 |D_\alpha|\,|\alpha|^{\tau_\alpha}
   > \max\{|D_\beta|,\beta^n\}\,\beta^{\tau_\alpha}.
\end{equation}
For positive $\alpha\ne r$ in $\sg$ we have $D_\alpha>0$ and $\delta_\alpha<0$. We may take $T(\beta)<1$ at every positive $\beta\in\sg$ and $T(\beta)\ne1$ throughout $\sg$.
\end{lemma}
\begin{proof}
The second derivative of $\log F(e^v)$ is the variance of $j$ with respect to the weights $([z^j]F)e^{jv}/F(e^v)$. The terms of degrees zero and one are positive, so this function is strictly convex for $e^v\le M_*$. The tangent at $\log|\alpha|$ has slope $\tau_\alpha>0$. The triangle inequality and the tangent inequality give
\[
 \frac{|\alpha|^{\tau_\alpha}}{|F(\alpha)|}
 \ \ge\ \frac{|\alpha|^{\tau_\alpha}}{F(|\alpha|)}
 \ \ge\ \frac{\beta^{\tau_\alpha}}{F(\beta)}
 \qquad(0<\beta\le M_*).
\]
The first inequality is strict for $\alpha$ off the positive real axis, by the terms of degrees zero and one. The second is strict for $\beta\ne|\alpha|$.

Set $Y_\alpha^*=F(\alpha)$ and $x_\alpha^*=y_\alpha^*=\alpha^nF(\alpha)$. The two solutions of
\[
 D_\alpha^*-F(\alpha)(D_\alpha^*)^2=\alpha^{2n}F(\alpha)
\]
tend to $0$ and $1/F(\alpha)$ as $n\to\infty$. Choose the first at $r$ and the second at the other roots in $\sg$. This choice respects complex conjugation. At $\alpha\ne r$ we have $0<|1/F(\alpha)|<1/4$. For $\beta\ne r$ the strict inequalities above give \eqref{dom} in the limit, and for $\beta=r$ its right hand side tends to zero. Thus \eqref{dom} holds simultaneously for all the indicated pairs when $n$ is sufficiently large. Also $1-2Y_\alpha^*D_\alpha^*$ tends to $1$ at $r$ and to $-1$ elsewhere.

Fix such an $n$. By density, choose $D,Y\in1+r^{2n}\A$ arbitrarily close to $D^*,Y^*$ in $\E$. Put $x=(D-YD^2)/r^n$ and $y=r^nY$. Since $D-YD^2\in r^{2n}\A$, both values lie in $r^n\A$. Setting $\delta=1-2YD$ gives the identities in \eqref{choice}. We can preserve all the strict inequalities and make both tuples
\[
 \left((1-2\alpha^\ell)x_\alpha/\alpha^n\right)_{\alpha\in\sg},
 \qquad
 \left((1-2\alpha^\ell)y_\alpha/\alpha^n\right)_{\alpha\in\sg}
\]
arbitrarily close to $(\gamma U_*(\alpha))_{\alpha\in\sg}$. Lemma~\ref{round} with $h=n$ applied to $(1-b(r))x$ and $(1-b(r))y$ now gives the step letters. For positive $\alpha\in\sg$ their total weight is at most $x_\alpha+y_\alpha$, arbitrarily close to $2\alpha^n F(\alpha)$. Taking $n$ sufficiently large and the approximation sufficiently close gives $x_\alpha+y_\alpha<1/4$. The five remaining letters contribute $5\alpha^\ell<1/4$, so $T(\alpha)<1$. Since $1-T(r)\ne0$, all its conjugates are nonzero.
\end{proof}

For $|z|\le r$ we have $|4x(z)y(z)|\le (x_r+y_r)^2<1$. Hence $\Delta(r)=\delta_r$ for the branch in \eqref{G}. In particular, if $0<\alpha<r$ is a conjugate of $r$, then
\[
 (\Delta(r))_\alpha=\delta_\alpha=-\Delta(\alpha).
\]
Fix $p\in\{1,2\}$ and take $k$ large enough that $a_k=pnk-(p+1)\ell>0$. Put $H_0=(1+r)(1-T(r))$. Substituting \eqref{choice} into \eqref{G} gives $G_k(r)=(D/r^n)^k/\delta$, so \eqref{split} gives
\begin{equation}\label{direction}
 v_k=r^{a_k}V(r)=r^{pnk-(p+1)\ell} V_0(r)
                   + H_0 D^{pk}/\delta^p .
\end{equation}
For every $\alpha\in\sg$, $(v_k)_\alpha$ tends to zero. If $\alpha\ne r$, the second term dominates the first since $|D_\alpha|>|\alpha|^n$. We suppress $p$ in the notation for $v_k$.

\subsection{Integral multiples and separation of the conjugates}\label{sec:finish}
The following lemma clears the denominators in \eqref{direction} uniformly for all sufficiently large $k$.

\begin{lemma}\label{denom}
For each $p=1,2$ there is a polynomial $C\in\NN[z]$ with $C(0)=1$ such that, for all sufficiently large $k$,
\[
 u_k=C(r)v_k\in\A,\qquad u_k\equiv(-1)^p\pmod{r\A}.
\]
\end{lemma}
\begin{proof}
By \eqref{suffix} and \eqref{V}, the product $(1-2r^\ell)(1-x-y)^p$ clears the denominators of $V_0(r)$. Put
\[
 W=(1-2r^\ell)(1-x-y)^p\delta^p .
\]
Then $W\ne0$ and $W\equiv(-1)^p\bmod r\A$. Expressing $1/W$ in the power basis of $\Q(r)$ shows that $W\A$ contains a nonzero integer. For every prime $q$, the ring $\A/q\A$ is finite since $f\bmod q$ is a nonzero polynomial. Filtering by the prime factors of the integer gives the finiteness of $\A/W\A$.

Since $W\equiv\pm1\bmod r\A$, the image of $r$ in this quotient is a unit. Choose positive integers $j,l$ with $r^j\equiv1\bmod W\A$ and $l\in W\A$. Then
\[
 C(z)=1+(l-1)z^j,\qquad C(r)\in W\A .
\]
For the trivial quotient take $C=1$. After multiplication by $C(r)$ the first term of \eqref{direction} belongs to $r\A$. In the second, $C(r)/\delta^p\in\A$ reduces to $(-1)^p$ modulo $r\A$, since $\delta\equiv-1$ and $C(r)\equiv1$. As $H_0,D\equiv1\bmod r\A$, this proves the congruence.
\end{proof}

A term $c_i z^i$ of $C$ gives $c_i$ copies of \eqref{cols} with shift $a_k+i$. Let $\mathcal M$ be the additive semigroup of finite sums of $r^j u_k$ for $j\ge0$, $p=1,2$ and all sufficiently large $k$. Thus every element of $\mathcal M$ is a sum of terms of \eqref{target} over the same base.

\begin{lemma}\label{cone}
The closure of $\mathcal M$ in $\E$ contains every $w\in\E$ with $w_r=0$ and
\[
 w_\alpha\ge0\quad(0<\alpha<r),\qquad
 w_\alpha\le0\quad(r<\alpha<1),\qquad \alpha\in\sg .
\]
\end{lemma}
\begin{proof}
Fix an orbit $\mathcal O$ of complex conjugation in $\sg\setminus\{r\}$ and choose $\alpha\in\mathcal O$. Take $p=2$ if $0<\alpha<r$ and $p=1$ otherwise. Since $C(r)>0$, we have $C(\alpha)\ne0$. By \eqref{direction},
\[
 (u_k)_\alpha\sim
 C(\alpha)(1+\alpha)(1-T(\alpha))\,D_\alpha^{pk}/\delta_\alpha^p.
\]
For positive $\alpha$, the sign is $(-1)^p$ since $D_\alpha>0$, $\delta_\alpha<0$ and $T(\alpha)<1$.

To obtain a limit supported on $\mathcal O$, let $L_\alpha$ be the product of the factors $z-\beta$ for the negative roots $\beta\in\sg\setminus\mathcal O$ and the factors
\[
 (1+z)^N(z^2-2\operatorname{Re}(\beta) z+|\beta|^2)
\]
for the nonreal pairs in $\sg\setminus\mathcal O$, one factor per pair. For $N$ sufficiently large all coefficients are nonnegative. Indeed, put $m=N+2$. The coefficient of $z^i$ in the displayed factor divided by $\binom{m}{i}$ is
\[
 \frac{i(i-1)-2\operatorname{Re}(\beta)i(m-i)
       +|\beta|^2(m-i)(m-i-1)}{m(m-1)} .
\]
At $t=i/m$ this differs by $O(1/m)$, uniformly in $i$, from $|t-\beta(1-t)|^2$. The latter has positive minimum on $[0,1]$. Since $-1\notin\sg$, we have $L_\alpha(\alpha)\ne0$. An empty product is one.

Put $j_k=\lfloor pk\tau_\alpha\rfloor$ and, evaluating $L_\alpha$ as a real polynomial at each coordinate, set
\[
 b_{k,\beta}=\beta^{j_k}L_\alpha(\beta)(u_k)_\beta
 \qquad(\beta\in\sg).
\]
For $\beta\notin\mathcal O$, we have $|b_{k,\beta}|/|b_{k,\alpha}|\to0$. In fact $L_\alpha(\beta)=0$ for negative or nonreal $\beta$ outside the orbit. For positive $\beta\notin\mathcal O$, \eqref{direction} gives
\[
 \limsup_{k\to\infty}
 \left|\frac{b_{k,\beta}}{b_{k,\alpha}}\right|^{1/(pk)}
 \le\frac{\beta^{\tau_\alpha}\max\{|D_\beta|,\beta^n\}}
          {|\alpha|^{\tau_\alpha}|D_\alpha|}<1
\]
by \eqref{dom}. Also $b_{k,\alpha}\to0$ and $b_{k,\alpha}\ne0$ for all sufficiently large $k$.

Pass to a subsequence with $b_{k,\alpha}/|b_{k,\alpha}|\to\omega$. For $j\ge0$ and $\lambda\ge0$ put
\[
 A_k(z)=z^{j+j_k}\sum_{i=0}^{\deg L_\alpha}
 \left\lfloor\frac{\lambda [z^i]L_\alpha}{|b_{k,\alpha}|}\right\rfloor z^i .
\]
Then $A_k(r)u_k\in\mathcal M$ and
\[
 \left| A_k(\beta)(u_k)_\beta-
 \frac{\lambda\beta^j b_{k,\beta}}{|b_{k,\alpha}|}\right|
 \le (1+\deg L_\alpha)|(u_k)_\beta|\longrightarrow0.
\]
Thus the limit is supported on $\mathcal O$ and its value at $\alpha$ is $\lambda\alpha^j\omega$.

For positive $\alpha$ this gives the required ray. For negative $\alpha$, taking $j=0,1$ gives both directions. If $\alpha$ is nonreal, take the representative with argument $\theta\in(0,\pi)$. The rays through $\alpha^j\omega$ for $0\le j\le\lfloor2\pi/\theta\rfloor$ have successive angular gaps at most $\theta<\pi$, including the last gap. Hence their positive cone is the whole plane. Adding the limits for the finitely many orbits proves the lemma.
\end{proof}

\begin{proof}[Proof of Theorem~\ref{main}]
Put $B=(1-T(r))^2$. For $h\ge1$ set
\[
 J^*_\alpha=\gamma_h\alpha^h U_*(\alpha),\qquad
 \gamma_h=\frac{B}{r^h U_*(r)} .
\]
Then $J_r^*=B$. For positive $\alpha\in\sg$ we have $B_\alpha=(1-T(\alpha))^2>0$ and
\[
 J_\alpha^*=B\left(\frac{\alpha}{r}\right)^h\frac{U_*(\alpha)}{U_*(r)} .
\]
This tends to zero for $\alpha<r$ and to $+\infty$ for $\alpha>r$. Fix $h$ so large that $\gamma_h>4K_*+2$ and $(B_\alpha-J^*_\alpha)_{\alpha\in\sg}$ satisfies the sign conditions of Lemma~\ref{cone}. By that lemma there is an $S\in\mathcal M$ such that $J=B-S\in\A$ satisfies the strict interpolation inequalities of Lemma~\ref{round} at $h,\gamma_h$.

It remains to arrange divisibility by $r^h$ in $\A$. Put $q=|f(0)|$. By Gauss's lemma, $\A/r\A\cong\Z/q\Z$. If $q=1$, then $r$ is a unit and we take $A_k=0$. Otherwise use $p=1$ in Lemma~\ref{denom}. The class of $u_k$ is a unit modulo $r^h\A$ since it is a unit modulo $r\A$ and $r\A/r^h\A$ is nilpotent. Successive subtraction of residue digits and division by $r$ give
\[
 A_k(z)=\sum_{i=0}^{h-1}j_i z^i,\qquad 0\le j_i<q,\qquad
 J\equiv A_k(r)u_k\pmod{r^h\A}.
\]
Since $h$ is fixed, $\max_{\alpha\in\sg}|A_k(\alpha)(u_k)_\alpha|\le h(q-1)\max_{\alpha\in\sg}|(u_k)_\alpha|\to0$. Thus for large $k$ the interpolation inequalities still hold for $J-A_k(r)u_k$. Applying Lemma~\ref{round} gives
\[
 B=S+A_k(r)u_k+P(r)+(1-2r^\ell)Q(r).
\]
The first two terms come from shifted copies of \eqref{cols}, the last two from free spheres and two-column maps. This proves \eqref{target}. All copies have the same step series, so \eqref{series} and \eqref{split} give
\[
 P_Z(z)\in\Q\bigl(z,\sqrt{1-4x(z)y(z)}\bigr).
\]
Lemma~\ref{model} gives $\rho_Z=r$ and the simple pole at $r$.
\end{proof}

\section{Rational series and conjugate radii}\label{sec:rational}

\subsection{The weak Perron condition}
The implication \ref{cond:rational-series}$\Rightarrow$\ref{cond:conjugates} in Theorem~\ref{rational} uses only the rationality of $P_Z$ and the fact that its coefficients are nonnegative integers.

\begin{proof}[Proof of Theorem~\ref{rational}]
Suppose \ref{cond:rational-series} holds. Write $a$ for the coefficient sequence of $P_Z$ and $D$ for the left shift. The recurrence for a rational series implies that the sequences $D^j a$, $j\ge0$, span a finite-dimensional rational vector space. Finitely many initial coordinates embed this space in some $\Q^m$, so its integral sequences form a subgroup of $\Z^m$. On this free abelian group $D$ has an integral matrix. With $\lambda$ denoting the first coordinate, we have
\[
 P_Z(z)=\lambda\bigl((1-zD)^{-1}a\bigr).
\]
Thus the reciprocal of each pole is an algebraic integer. By Pringsheim's theorem $r$ is a pole. The reduced numerator and denominator are coprime over $\Q$, so every conjugate of $r$ is a pole. This proves \ref{cond:conjugates}.

Suppose \ref{cond:conjugates} holds. Let $\alpha$ be a conjugate with $|\alpha|=r$ and let $G$ be the Galois group of a splitting field in $\C$. Choose $\tau,\nu\in G$ with $\tau r=\alpha$ and $\nu r=\bar\alpha$. Then $r^2=(\tau r)(\nu r)$. The multiplicative group generated by the conjugates of $r$ is finitely generated. Divide out its torsion subgroup and embed the resulting free abelian group additively in a Euclidean space. Writing $v_\sigma$ for the image of $\sigma r$, we have
\[
 2v_\sigma=v_{\sigma\tau}+v_{\sigma\nu}.
\]
By the parallelogram law,
\[
 \sum_{\sigma\in G}\|v_{\sigma\tau}-v_{\sigma\nu}\|^2
 =\sum_{\sigma\in G}
 \bigl(2\|v_{\sigma\tau}\|^2+2\|v_{\sigma\nu}\|^2-4\|v_\sigma\|^2\bigr)=0 .
\]
Hence $v_\tau=v_\nu=v_1$, so $\alpha/r$ is a root of unity. Taking $d$ divisible by the orders of all these roots of unity, we obtain $\alpha^d=r^d$ whenever $|\alpha|=r$. All other conjugates of $r^d$ have strictly larger modulus. Thus $r^{-d}$ is Perron, proving \ref{cond:weak-perron}. Conversely, if $r^{-d}$ is Perron, transitivity of integrality gives the integrality of $1/r$, and taking $d$th powers gives $|\alpha|\ge r$.

To prove \ref{cond:weak-perron} implies \ref{cond:rational-series}, first suppose $1/r$ is Perron. Use the notation of Section~\ref{sec:approx}. Taking the reciprocal of the monic minimal polynomial of $1/r$ gives $|f(0)|=1$. Hence $r$ is a unit of $\A$ and $r^h\A=\A$ for all $h$.

Choose $\ell$ with $2r^\ell<1/4$. In addition to two letters of degree $\ell$ take $a_j=\lfloor r^{-j}/2\rfloor$ letters of degree $j$ for $j$ sufficiently large. Put
\[
 b=2z^\ell,\qquad b_j=a_j z^j,\qquad
 T=b+b_j,\qquad B=(1-T(r))^2>0 .
\]
Since $a_jr^j\le1/2$, we have $T(r)<1$. Using the $X$-letters of each degree as columns gives two injective maps with $V=1-b$ and $V=1-b_j$, respectively. Thus it suffices to find $P,Q,Q_h\in z\NN[z]$ with
\begin{equation}\label{rattarget}
 B=P(r)+(1-b(r))Q(r)+(1-b_j(r))Q_h(r).
\end{equation}
For $h>j$ set
\[
 c_h=\left\lfloor\frac{B}{r^{h-j}U_*(r)}\right\rfloor,\qquad
 Q_h(z)=c_h z^{h-j}U_*(z),\qquad \gamma_h=a_j c_h .
\]
Fix $j$ large enough that $a_j>0$. Then $\gamma_h\to\infty$ as $h\to\infty$. For $w=B-(1-b_j(r))Q_h(r)$ we have
\[
 \frac{w_\alpha}{\gamma_h\alpha^h}
 =\frac{B_\alpha}{a_j c_h\alpha^h}
   +\left(1-\frac{1}{a_j\alpha^j}\right)U_*(\alpha)
 \qquad(\alpha\in\sg).
\]
Since $c_h r^{h-j}\to B/U_*(r)$, the right hand side at $r$ tends to $U_*(r)$. At every other $\alpha\in\sg$ the first term tends to zero since $|\alpha|>r$. The limiting difference from $U_*(\alpha)$ is $-U_*(\alpha)/(a_j\alpha^j)$, which tends to zero as $j\to\infty$.

By continuity of interpolation, choose $j$ so that the polynomial interpolating these limiting differences has coefficients of absolute value $<1/4$. With this $j$ fixed, choose $h$ so large that the coefficients for the actual differences have absolute value $<1/2$ and $\gamma_h>4K_*+2$. Lemma~\ref{round} applied to $w$ gives \eqref{rattarget}. By Lemma~\ref{model} the series
\[
 P_Z(z)=\frac{1}{(1-T)^2-P-(1-b)Q-(1-b_j)Q_h}
\]
has radius $r$ and a simple pole at $r$.

If $r^{-d}$ is Perron, apply this construction to $r^d$. Multiply the letter weights, shifts and free sphere loop degrees by $d$. The last $X$-letter still distinguishes the images of the columns in either parity, so $K=0$ for both maps. Thus \eqref{series} replaces $P_Z(z)$ by $P_Z(z^d)$, which has radius $r$ and a simple pole at $r$.
\end{proof}

\begin{corollary}\label{cor:degree}
For a real algebraic number $0<r<1$, the minimum degree over $\Q(z)$ of an algebraic loop space series with radius $r$ is one if $1/r$ is weak Perron and two otherwise.
\end{corollary}
\begin{proof}
Theorem~\ref{main} gives the upper bound two. Degree one is equivalent to rationality, so the assertion follows from Theorem~\ref{rational}.
\end{proof}

\subsection{The two roots of \texorpdfstring{$9z^2-9z+1$}{9z squared - 9z + 1}}\label{sec:certificate}
Put $r=(3+\sqrt5)/6$ and $r'=1-r$. For the smaller root take $A=S^2\vee S^2\vee S^2$ and $Z'=(A\times A)\vee A$. Substituting $T=P=3z$ in Lemma~\ref{model} gives
\[
 P_{Z'}(z)=\frac{1}{(1-3z)^2-3z}
           =\frac{1}{1-9z+9z^2},\qquad
 \rho_{Z'}=\frac{3-\sqrt5}{6}.
\]
The complex $Z'$ has $4^2+3=19$ cells and dimension four. For $r$ we use Lemma~\ref{walk} with $p=2$ and $k=3$.

\paragraph{The step polynomials.}
For $v\in\Z[r]$ and $h\ge1$, write $v/r^h=(a+br)/9^j$ with $a,b\in\Z$ and $j\ge0$ minimal. This is possible since $r^{-1}=9(1-r)$ and $r^2=r-1/9$. Starting with $(a+bz)(z-z^2)^j$, reduce the coefficients in descending degrees through degree two. If the coefficient of $z^i$ is $9q_i+d_i$ with $0\le d_i<9$, replace $9q_i z^i$ by $9q_i z^{i-1}-q_i z^{i-2}$. Denote by $E_h(v)$ the resulting polynomial multiplied by $z^h$. Then $E_h(v)(r)=v$ and only the coefficients in degrees $h,h+1$ can be negative.

Omit the neutral letters and give $S,J,F_0$ weight $32$. Put
\[
 g=243r^{35},\quad x=3r^{15},\quad y=g(1-xg),\quad
 \delta=2xg-1,\quad s=r^{32},\quad T=x+y+3s .
\]
Take $Q_+(z)=3z^{15}$, $Q_-(z)=E_{33}(y)$ and $P_+=P_-=0$. Then $T<1$, $\delta>0$, $\delta^2=1-4xy$ and $2x/(1+\delta)=1/g$. The conjugate $\delta'=1458(r')^{50}-1$ is negative. Since $d=7$, Lemma~\ref{walk} and \eqref{MK} give at $r$
\begin{align*}
 L&=(1-x-y)^{-1},\qquad G=g^{-3}/\delta,\qquad
 U=L+sL^2+s^2(L^2-G^2),\\
 R&=(1-T)^{-2},\quad M=(7-sU)/(1-T),\quad
 K=M-R(7-7T-s),\quad V=(M+rK)/R .
\end{align*}
Writing primes for conjugation, we obtain $1<V<2$ and $10^{87}<V'<10^{88}$.

\paragraph{The multiplicities.}
Put $D_0=(1-x-y)^2\delta^2$ and $B_0=(1-T)^2$. Choose the auxiliary constants $\eta=0.00012$ and $0.55$ so that the resulting coefficient vectors have nonnegative entries. To choose the number of copies at each shift, solve
\[
 D_0 r^{170}(a+b r)=\eta,\qquad
 D_0'(r')^{170}(a+b r')=
 \frac{B_0'-0.55(B_0-\eta V)(r'/r)^{60}}{V'} .
\]
Rounding $a,b$ to the nearest integers gives
\[
\begin{aligned}
 A&=\text{\ttfamily\small 28542099008685313582332382745584930455112096476381974205824674606},\\
 B_1&=-\text{\ttfamily\small 32706335133159328765363716914386988049987891771123113059066278588}.
\end{aligned}
\]
Set
\begin{align*}
 N_*&=(1-x-y)^2\delta^2 r^{170}(A+B_1 r),\\
 N(z)&=E_{100}(N_*),\qquad
 P(z)=E_{60}\big((1-T)^2-N_* V\big).
\end{align*}
Here $N_*V\in\Z[r]$. Indeed, $1/9=r-r^2$ and $r^{-1}=9(1-r)$ imply $g^{-1}\in\Z[r]$, and $D_0$ clears the remaining denominators in $V$ by \eqref{V}. For $Q_-,N,P$ the pairs of coefficients in degrees $h,h+1$ are $(2,15)$, $(49,37)$ and $(51,28)$, respectively. All other coefficients are nonnegative by construction. The degrees and multiplicities are
\[
\begin{array}{lrrr}
\toprule
 &\text{Least degree}&\text{Greatest degree}&\text{Sum of coefficients}\\
\midrule
\text{Plus letters}&15&15&3\\
\text{Minus letters}&33&75&160\\
\text{Three markers}&32&32&3\\
N\ \text{(shifts)}&100&407&1241\\
P\ \text{(free spheres)}&60&481&1808\\
\bottomrule
\end{array}
\]
For each $i$ take $[z^i]N$ copies of \eqref{cols} with shift $i$ and $[z^i]P$ free $(i+1)$-spheres. Since $N(r)=N_*$ and $P(r)=B_0-N_*V$, we have
\[
 N(r)(M+rK)+RP(r)=R\bigl(N_*V+B_0-N_*V\bigr)=1 .
\]
Thus $\rho_Z=r$ by Lemma~\ref{model}. Equations \eqref{G} and \eqref{suffix} give degree at most two. Since $0<r'<r$, Theorem~\ref{rational} rules out degree one.

There are $166$ letters. Each copy contributes seven spheres and $7\cdot166+1$ attaching cells. Counting the basepoint, we obtain
\begin{align*}
 \#\{\text{cells of }Z\}&=167^2+1241(7+7\cdot166+1)+1808=1\,481\,667,\\
 \dim Z&=\max(2\cdot75+2,\ 407+75+2,\ 481+1)=484 .
\end{align*}

\section*{Declaration of AI use}
The authors conceived the original ideas and interpreted all results. AI tools (Codex, ChatGPT, and Astra 6.3) were used to assist in the formulation of methods and proofs.

\bibliographystyle{plain}

\end{document}